\documentclass[10pt]{amsart}

\usepackage{amssymb, mathtools, delimset}
\usepackage{enumitem, etoolbox}
\usepackage{array, booktabs, floatrow}
\usepackage[nopatch=footnote]{microtype}
\usepackage{xcolor, tikz}
\usetikzlibrary{decorations.pathreplacing}
\tikzset{
graph edge/.style={line width=0.65pt},
graph vertex/.style={circle, fill=black, inner sep=1.3pt},
segment brace/.style={decorate, decoration={brace, mirror, amplitude=3pt}}
}

\usepackage[numbers, sort&compress, nonamebreak, longnamesfirst]{natbib}
\usepackage[
backref=page,
colorlinks=true,
linkcolor=blue,
citecolor=green!40!black,
urlcolor=cyan!45!black
]{hyperref}
\usepackage{aliascnt}
\usepackage[capitalise, nameinlink]{cleveref}

\setlist{itemsep=1pt, parsep=2pt, topsep=0.5pt, partopsep=0pt, leftmargin=17pt}
\allowdisplaybreaks
\newtheorem{theorem}{Theorem}
\newaliascnt{lemma}{theorem}

\aliascntresetthe{lemma}
\newaliascnt{proposition}{theorem}

\aliascntresetthe{proposition}
\newaliascnt{corollary}{theorem}

\aliascntresetthe{corollary}
\newaliascnt{conjecture}{theorem}

\aliascntresetthe{conjecture}

\makeatletter
\patchcmd{\NAT@citexnum}
{\NAT@test{\@ne}}
{\NAT@hyper@{\NAT@test{\@ne}}}
{}{\PackageError{schur-positive-partitions}{Could not link citation authors}{}}
\let\universal@citexnum\NAT@citexnum
\def\NAT@citexnum[#1][#2]#3{%
\ifNAT@swa\else
\ifnum\NAT@ctype=\z@
\@tempcnta\z@
\@for\@citeb:=#3\do{\advance\@tempcnta\@ne}%
\ifnum\@tempcnta=\tw@
\def\NAT@separator{\ and\NAT@penalty}%
\def\NAT@yrsep{\ and}%
\fi
\fi
\fi
\universal@citexnum[#1][#2]{#3}}
\makeatother

\makeatletter
\appto{\thm@space@setup}{%
\thm@preskip=\parskip
\thm@postskip=0pt\relax}
\newif\ifuniversal@inresult
\newdimen\universal@proofsep
\newcommand{\universal@trackresult}[1]{%
\AtBeginEnvironment{#1}{%
\universal@inresulttrue
\global\universal@proofsep=0pt\relax}}
\forcsvlist{\universal@trackresult}
{theorem,lemma,proposition,corollary,conjecture}
\newcommand{\universal@tracklist}{%
\ifuniversal@inresult
\ifdim\dimexpr\parskip+4pt\relax>\universal@proofsep
\global\universal@proofsep=\dimexpr\parskip+4pt\relax
\fi
\fi}
\AtBeginEnvironment{enumerate}{\universal@tracklist}
\expandafter\patchcmd\csname\string\proof\endcsname
{\trivlist}{%
\trivlist
\ifdim\universal@proofsep>0pt
\@topsep=\universal@proofsep
\else
\@topsep=3pt
\fi
\@topsepadd=0pt\relax
\global\universal@proofsep=0pt\relax}
{}{\PackageError{schur-positive-partitions}{Could not adjust proof spacing}{}}
\makeatother

\makeatletter
\AddToHook{begindocument/end}{%
\def\ltx@label#1{\universal@displaylabel#1\@nil}}
\def\universal@displaylabel{%
\@ifnextchar[\universal@displaylabel@typed\universal@displaylabel@plain}
\def\universal@displaylabel@typed[#1]#2\@nil{\cref@label[#1]{#2}}
\def\universal@displaylabel@plain#1\@nil{\cref@label{#1}}
\makeatother

\crefrangelabelformat{equation}{\textup{(#3#1#4)--(#5#2#6)}}
\crefformat{itm}{\upshape#2#1#3}
\crefformat{wolfgang}{#2Wolfgang's criterion#3}
\Crefformat{wolfgang}{#2Wolfgang's criterion#3}
\creflabelformat{def}{\upshape(#2#1)#3}
\crefname{def}{Def.}{Defs.}
\Crefname{def}{Def.}{Defs.}
\crefname{conjecture}{Conjecture}{Conjectures}
\Crefname{conjecture}{Conjecture}{Conjectures}
\crefname{equation}{Eq.}{Eqs.}
\Crefname{equation}{Eq.}{Eqs.}
\crefname{ineq}{Ineq.}{Ineqs.}
\Crefname{ineq}{Ineq.}{Ineqs.}
\crefname{table}{Tab.}{Tabs.}
\Crefname{table}{Tab.}{Tabs.}
\crefname{figure}{Fig.}{Figs.}
\Crefname{figure}{Fig.}{Figs.}
\crefformat{section}{#2\S#1#3}
\crefrangeformat{section}{#3\S\S#1#4--#5#2#6}
\crefmultiformat{section}{#2\S\S#1#3}{ and~#2#1#3}
{, #2#1#3}{, and~#2#1#3}
\Crefformat{section}{Section~#2#1#3}
\Crefrangeformat{section}{Sections~#3#1#4--#5#2#6}
\Crefmultiformat{section}{Sections~#2#1#3}{ and~#2#1#3}
{, #2#1#3}{, and~#2#1#3}
\crefalias{subsection}{section}

\newcommand{\Coeff}[2]{\brk[s]1{#1}#2}
\hypersetup{pdftitle={Universal Schur positivity characterizes hooks},
pdfauthor={David G.L. Wang and Kiran Zahoor}}

\title[Universal Schur positivity characterizes hooks]{Universal Schur positivity characterizes hooks}
\author[D.G.L.~Wang]{David G.L. Wang}
\address{School of Mathematics and Statistics \&
MIIT Key Laboratory of Mathematical Theory and Computation in Information Security,
Beijing Institute of Technology,
Beijing 102400, P.R. China}
\email{glw@bit.edu.cn}
\author[K.~Zahoor]{Kiran Zahoor}
\address{School of Mathematics and Statistics,
Beijing Institute of Technology,
Beijing 100081, P.R. China}
\email{kiranzahoor@bit.edu.cn}
\thanks{This work was supported by the General Program of the National Natural
Science Foundation of China (Grant No.~12171034).}
\subjclass[2020]{Primary 05E05, Secondary 05C15}
\keywords{Chromatic symmetric function, Schur coefficient, hook partition,
complete multipartite graph}
\date{}

\begin{document}
\begin{abstract}
Kravitz asked which partitions index nonnegative Schur coefficients in every chromatic symmetric function of the corresponding degree. The Omega Institute established that these are precisely the hooks. We give a short, purely combinatorial proof using special rim-hook tabloids. For each nonhook partition, we compute the exact negative Schur coefficient of a complete multipartite graph by counting the possible positions of a single downward step.
\end{abstract}
\maketitle

\citet[Def.~2.1]{Sta95} defined the chromatic symmetric function of a finite
simple graph~$G$ by $X_G=\sum_\kappa\prod_{v\in V(G)}x_{\kappa(v)}$,
where the sum runs over all proper colorings of~$G$ by positive integers.
We write $\Coeff{s_\lambda}{X_G}$ for the coefficient of~$s_\lambda$ in~$X_G$.
A \emph{hook} is a partition with at most one part greater than one.
\citet[Thm.~1.1]{Kra26} proved that a partition~$\lambda$ of~$n$
has a nonnegative coefficient of~$e_\lambda$ in~$X_G$
for every graph~$G$ of order~$n$ if and only if it is a hook.
He then asked which partitions have this universal property in the Schur basis
\citep[\S1.2]{Kra26}.
\citet[Thm.~1.1]{Omega26} announced the answer to be all hooks.

\begin{theorem}[\citeauthor{Omega26}]
\label{thm:hook=s+.universal}
For a partition~$\lambda$ of~$n\ge 1$,
the coefficient of~$s_\lambda$ in~$X_G$ is nonnegative for every graph~$G$
of order~$n$ if and only if $\lambda$ is a hook.
\end{theorem}

The proof of the backward direction is due to \citet[Thm.~1.1]{Kal15}, 
who expressed each hook coefficient as a nonnegative 
weighted sum over the acyclic orientations of the graph~$G$.
For every nonhook partition~$\lambda$,
the Omega Institute~\cite{Omega26} finds a negative coefficient
for a complete multipartite graph by an \emph{alternant calculation}.
In the complete multipartite graph~$K_\mu$ with block sizes~$\mu_i$,
two vertices are adjacent if and only if they lie in different blocks.

We give a short, purely combinatorial proof of \cref{thm:hook=s+.universal}.
For each nonhook~$\lambda$,
both proofs obtain the block sizes of a complete multipartite graph
by moving one cell in the diagram of~$\lambda$.
We apply the special rim-hook tabloid formula of \citet[Thm.~3.1]{WW20}
to show that each contributing tabloid has negative sign
and to compute the exact coefficient of~$s_\lambda$ in~$X_{K_\mu}$.

We draw partition diagrams in French notation with Row $1$ at the bottom.
A \emph{special rim-hook tabloid} tiles the diagram with ribbons
that start in the first column and take unit steps to the right or downward.
For a tabloid~$T$,
let~$\pi(T)$ record its ribbon lengths in weakly decreasing order
and let~$v(T)$ count its downward steps.
Let~$N_G(\eta)$ count the partitions of~$V(G)$ into stable sets of sizes~$\eta_i$.
Write $\eta^!=\prod_{i\ge 1}\mathsf{v}_i(\eta)!$, 
where~$\mathsf{v}_i(\eta)$ is the multiplicity of part~$i$ in~$\eta$.
Then each such stable partition contributes $\eta^!m_\eta$ to~$X_G$, 
where~$m_\eta$ is the monomial symmetric function indexed by $\eta$.
\citet[Thm.~3.1]{WW20} proved the following coefficient formula.

\begin{theorem}[\citeauthor{WW20}]
\label{thm:s-coeff}
For any graph~$G$ and partition~$\lambda$ of~$\abs{V(G)}$,
summing over the special rim-hook tabloids~$T$ of shape~$\lambda$ gives
\[
\Coeff{s_\lambda}{X_G}
=\sum_T(-1)^{v(T)}\pi(T)^!N_G\brk1{\pi(T)}.
\]
\end{theorem}

The following theorem proves the forward direction of
\cref{thm:hook=s+.universal} by giving a graph for every nonhook partition.

\begin{theorem}
\label{thm:explicit-witness}
Let~$\lambda=(\lambda_1,\dots,\lambda_l)$ be a nonhook partition.
Let $\mu$ be the partition obtained by moving one cell from the last row of
length~$\lambda_2$ to the first row of $\lambda$.
Then $\Coeff{s_\lambda}{X_{K_\mu}}=-c_\lambda\mu^!<0$, 
where~$c_\lambda$ counts the occurrences of~$(\lambda_1,\lambda_2)$
as consecutive parts of~$\lambda$. 
\end{theorem}

\begin{proof}
Let $G=K_\mu$.
Let $T$ be any special rim-hook tabloid of shape $\lambda$ such that $N_G(\pi(T))>0$.
Then~$G$ has a stable partition $\eta$ whose block sizes form the lengths of ribbons in $T$.
Since $G$ is complete multipartite,
every stable set in $\eta$ is contained in a block of $G$.
Thus~$\eta$ has at least $l$ blocks, and~$T$ has at least $l$ ribbons.
Since $T$ is special, $\eta$ has at most $l$ blocks,
and the blocks of $\eta$ thus coincide with the blocks of $G$.
Therefore, $\pi(T)=\mu$ and $N_G(\mu)=1$.

Since $\lambda\ne\mu$, $T$ has a downward step.
Let~$j$ be the first column containing a downward step in~$T$.
For any $k\ge 1$, let $R_k$ be the set of ribbons of $T$ that have length at least $k$.
On one hand, we have $\abs{R_k}=\mu_k'$
since $\pi(T)=\mu$, where the prime denotes conjugate.
On the other hand, we have $\abs{R_j}<\lambda_j'$,
since every ribbon goes only horizontally before Column $j$
and since some ribbon takes a downward step in Column~$j$.
Since every column beyond Column~$\lambda_2$ has at most one cell,
which makes a downward step impossible,
we find $j\le \lambda_2$.
Now, by the definition of $\mu$,
\[
\mu_k'=\begin{dcases*}
\lambda_k', & if $k<\lambda_2$,
\\
\lambda_k'-1, & if $k=\lambda_2$.
\end{dcases*}
\]
Therefore, $j=\lambda_2$ and $\abs{R_j}=\lambda_j'-1$.
As a result, the unique downward step in~$T$ lies in Column~$j$.
Every nonzero summand in \cref{thm:s-coeff} is therefore negative.
Hence $\Coeff{s_\lambda}{X_G}\le 0$.

To show that it is strictly negative and obtain the exact coefficient, 
we count the contributing tabloids.
Suppose that the step goes from Row~$i+1$ to Row~$i$.
The upper row has length~$\lambda_2$,
and its ribbon continues along Row~$i$ from Column~$j$ to the end.
Thus that ribbon has length $\lambda_i+1$.
All other ribbons are horizontal and have length at most~$\lambda_1$.
Since the longest part of~$\mu$ is~$\lambda_1+1$,
we must have $\lambda_i=\lambda_1$.
Conversely,
each consecutive pair~$(\lambda_1,\lambda_2)$ gives one such tabloid
by placing the downward step between those rows
and taking all remaining ribbons horizontally.
Therefore there are exactly~$c_\lambda$ contributing tabloids.
By \cref{thm:s-coeff}, $\Coeff{s_\lambda}{X_G}=-c_\lambda\mu^!$.
\end{proof}

\begin{figure}[htbp]
\centering
\begin{tikzpicture}[x=4.5mm, y=4.5mm,
boundary/.style={line width=0.6pt}, cell/.style={draw=black!55, thin}]
\fill[black!28] (2,2) rectangle (3,3);
\foreach \x in {1,2} {\draw[cell] (\x,0)--(\x,3);}
\draw[cell] (0,1)--(3,1) (0,2)--(3,2) (3,0)--(3,1);
\draw[boundary] (0,0)--(4,0)--(4,1)--(3,1)--(3,3)--(0,3)--cycle;
\node[below] at (2,-0.15) {$\lambda=(4,3,3)$};

\draw[->] (5.1,1.55)--(10.9,1.55) node[midway,above,font=\footnotesize] {Move one cell};

\begin{scope}[shift={(11.6,0)}]
\fill[black!28] (4,0) rectangle (5,1);
\draw[cell] (1,0)--(1,3) (2,0)--(2,2) (3,0)--(3,1) (4,0)--(4,1)
(0,1)--(3,1) (0,2)--(2,2);
\draw[boundary] (0,0)--(5,0)--(5,1)--(3,1)--(3,2)--(2,2)--(2,3)--(0,3)--cycle;
\node[below] at (2.5,-0.15) {$\mu=(5,3,2)$};
\end{scope}

\begin{scope}[shift={(20.6,0)}]
\fill[black!12] (0,1)--(2,1)--(2,0)--(4,0)--(4,1)--(3,1)--(3,2)--(0,2)--cycle;
\draw[cell] (1,0)--(1,3) (2,1)--(2,3) (3,0)--(3,1) (2,1)--(3,1);
\draw[boundary] (0,0)--(4,0)--(4,1)--(3,1)--(3,3)--(0,3)--cycle
(0,2)--(3,2) (0,1)--(2,1)--(2,0);
\draw[->, line width=0.9pt] (2.5,1.55)--(2.5,0.45);
\foreach \y/\len in {2.5/3,1.5/5,0.5/2} {
\node[left,font=\footnotesize] at (0,\y) {$\len$};
}
\node[below] at (2,-0.15) {Tabloid of shape~$\lambda$};
\end{scope}
\end{tikzpicture}
\caption{The shaded cell moves from Row~$3$ of $\lambda$ to Row~$1$ of $\mu$.
The tabloid of shape~$\lambda$ has ribbon lengths $5$, $3$, and~$2$.
The unique downward step lies in Column~$3$ and gives the negative sign.}
\label{fig:explicit-witness}
\end{figure}
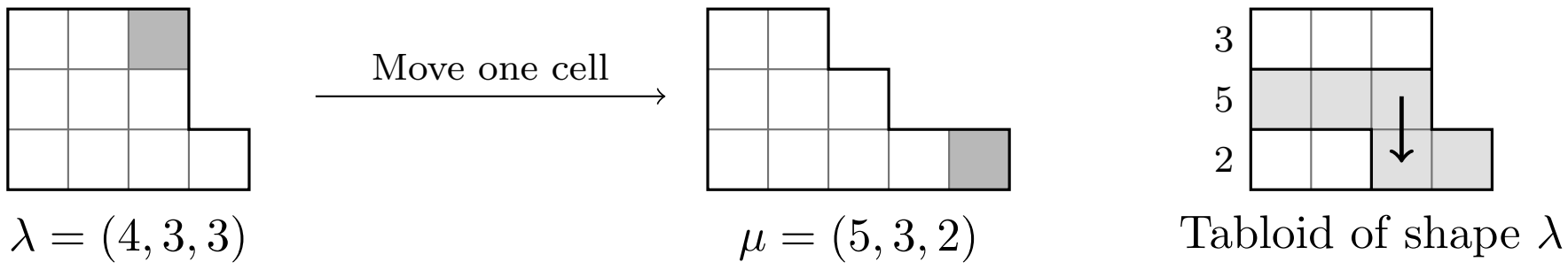

Our proof takes an approach that is different from the one of \citeauthor{Omega26}, 
and may use different complete multipartite graphs.
The graph~$K_\nu$ is constructed by moving a cell
from the last to the first row of a repeated length of at least two,
or from Row~$2$ to Row~$1$ if no such length repeats.
For instance, 
for $\lambda=(4,3,3)$,
they used $\nu=(4,4,2)$ and showed $\Coeff{s_{433}}{X_{K_\nu}}=-2$, 
while \cref{thm:explicit-witness} shows $\Coeff{s_{433}}{X_{K_\mu}}=-1$ for $\mu=(5,3,2)$.
\Cref{fig:explicit-witness} shows our cell move and the unique contributing tabloid.

\noindent\textbf{AI disclosure.}
The authors developed the central mathematical idea.
The authors used OpenAI's Codex to check aspects of the proof
and coefficient calculation and to assist with literature searches
and manuscript editing.
The authors take full responsibility for the mathematical arguments and the final text.

\noindent\textbf{Data availability.}
The proof uses no external data.

\end{document}